\documentclass[a4paper,12pt]{article}
\usepackage{amsmath,amssymb,amsxtra,amsthm,mathtools}

\theoremstyle{plain}
\newtheorem{theorem}{Theorem}[section]
\newtheorem{lemma}[theorem]{Lemma}

\newtheorem{assumption}[theorem]{Assumption}
\theoremstyle{definition}

\newtheorem{remark}[theorem]{Remark}

\makeatletter
 \def\address#1#2{\begingroup
 \noindent\parbox[t]{7.8cm}{%
 \small{\scshape\ignorespaces#1}\par\vskip0ex
 \noindent\small{\itshape E-mail}%
 \/: #2\par\vskip4ex}\hfill%
 \endgroup}%
\makeatother

\newcommand{\re}{\mathbb{R}}
\def\bra#1{\langle {#1} \rangle }
\def\r2n{\re^n\times (\re^n\!\setminus\!\{ 0\})}
\def\dbar{\mbox{\setbox0=\hbox{$d$}$d$\kern-.55\wd0\vbox{%
\hrule height.1ex width.75\wd0\kern1.3ex}}}

\date{}
\begin{document}
\title{Remarks on Estimates in Modulation Spaces and Wiener-amalgam Spaces for Schr\"odinger Evolution
Operators with perturbed harmonic oscillators
}

\author{Yoshiaki Odashima, Shingo Ito and Keiichi Kato
}
\maketitle

\begin{abstract}
In this paper, we give estimates for the solution to the
 Schr\"odinger equation with perturbed harmonic oscillators
 in modulation spaces by the norm of the initial functions in Wiener-amalgam spaces, which follows the previous paper \cite{H-K-T} by K. Hamaoka, S. Takizawa and one of the authors.
\end{abstract}

\section{Introduction}
In this paper, we shall give estimates for the solution to the time
 dependent Schr\"odinger equation with perturbed harmonic oscillators,
    \begin{align}
    \begin{cases}
    i\partial_t u(t,x)=-\frac{1}{2}\Delta u(t,x)
+\frac{1}{2}|x|^2 u(t,x) +v(t,x) u(t,x),  &(t,x)\in
    \re\times\re^n,\\
    u(0,x)=u_0(x), &x\in \re^n,
    \end{cases}
   \label{SE}
    \end{align}
 in modulation spaces by the norm of the initial function in Wiener-amalgam spaces and vice versa.
Here $i= \sqrt{-1}$,  $u(t,x)$ is a complex valued function of
 $(t,x) \in {\mathbb R} \times {\mathbb R}^n$, $v(t,x)$ is a real valued
 function of $(t,x) \in {\mathbb R} \times {\mathbb R}^n$,
 $u_0(x)$ is a complex valued function of $x \in {\mathbb R}^n$,
 $\partial_t u= {\partial u}/{\partial t}$ and
 $\Delta u= \sum^{n}_{j=1} {\partial^2 u }/{ \partial x_j^2}$.

It is shown that the solutions in modulation spaces $M^{p,q}$ with $q\ge p$ are estimated by the Wiener-amalgam spaces $W^{p,q}$ of the initial functions with the same index
under the following condition on the potential $v$.
\begin{assumption}
\label{ass1-1}
 $v \in C^{\infty}({\mathbb R} \times {\mathbb R}^n)$ and there exists a positive number $\epsilon $ such that
 for all multi-indices $\alpha$
 there exists $C_\alpha >0$ such that
    \begin{align}
    \label{assumption_V}
    |\partial^\alpha_xv(t,x)|\le C_{\alpha}(1+|x|)^{2-\epsilon -|\alpha |},
    \quad (t,x)\in \re\times\re^n .
    \end{align}
\end{assumption}
There are a large number of works devoted to study the Schr\"odinger equations.
Particularly, in the context of the modulation spaces $M^{p,q}$,
 these types of issues were initiated in the works of
 B\'{e}nyi-Gr\"{o}chenig-Okoudjou-Rogers \cite{Benyi et all},
 Wang-Hudzik \cite{Wang-Hudzik} and Wang-Zhao-Guo \cite{WZG}, and these
 works have been developed by a number of authors using a large variety of
 methods (see, for example,  B\'{e}nyi-Okoudjou \cite{Benyi-Okoudjou},
 Cordero-Nicola \cite{Cordero Nicola JFA 2008},
\cite{Cordero Nicola MN 2008},
 Kobayashi-Sugimoto \cite{KS}, Miyachi-Nicola-Rivetti-Tabacco-Tomita
 \cite{Miyachi-NicolaRivetti-Tabacco-Tomita}, Tomita \cite{Tomita},
 Wang-Huang \cite{Wang Huang}).
The precise definition of modulation spaces will be given in Section \ref{Preliminaries}, but the main idea of these spaces is to consider
 the space variable and the variable of its Fourier transform
 simultaneously.

To state our results, we define the Schr\"odinger operator of a free
 particle  $e^{\frac{1}{2}it\Delta}$ by
    $$(e^{\frac{1}{2}it\Delta}f)(x)=
    \mathcal{F}^{-1}_{\xi\to x}[e^{-\frac{1}{2}it|\xi|^2}
    \mathcal{F}f(\xi)](x), \quad f\in\mathcal{S}(\re^n).$$
Here we use the notation
 $\mathcal{F}f(\xi)=\int_{\re^n}f(x)e^{-ix\cdot\xi}dx$ for the Fourier
 transform of $f$ and
 $\mathcal{F}^{-1}f(x)=\int_{\re^n} f(\xi)e^{ix\cdot\xi}\dbar\xi$ with
 $\dbar\xi =(2\pi)^{-n}d\xi$ for the inverse Fourier transform of $f$.
The Schr\"odinger operator of harmonic oscillators $e^{\frac{1}{2}it(\Delta - |x|^2)}$ is defined by the map from $\varphi\in L^2(\re^n)$ to the solution $u(t,x)$ of the initial value problem
\begin{equation*}
 \begin{cases}
  i \partial_t u = -\frac{1}{2}\Delta u +\frac{1}{2}|x|^2 u, \\
  u(0,x)=\varphi .
 \end{cases}
\end{equation*}
The following theorems are our main results.

\begin{theorem}
\label{main-estimate}
 Suppose that $1\le p, q \le \infty$ satisfy one of the three conditions
\begin{equation}
 \begin{cases}
n/ \epsilon <p\le q=\infty ,\\
 n/ \epsilon \le p\le q<\infty ,\\
p < n/ \epsilon \
\text{and} \ p \le q < \frac{np}{n-p\epsilon}.
\end{cases}
\end{equation}
Let $\varphi_0\in\mathcal{S}(\re^n)\backslash\{ 0\}$ and
set $\varphi (t,x)=e^{\frac{1}{2}it(\Delta -|x|^2)} \varphi_0(x)$.
If $v$ satisfies Assumption \ref{ass1-1},
then
 there exist $T>0$ and $C>0$ such that
    \begin{align*}
    \| u(t,\cdot) \|_{M^{p,q}_{\varphi (t,\cdot)}}
    \le C \|u_0\|_{W^{p,q}_{\varphi_0}},
    \quad u_0\in\mathcal{S}(\re^n)
    \end{align*}
 for all $t\in [-T,T]$, where $u(t,x)$ denotes the solution of
 \eqref{SE} in $C(\re ;L^2(\re^n))$
 with $u(0,x)=u_0(x)$.
\end{theorem}
\begin{theorem}
\label{main-estimate-2}
 Suppose that $1\le p, q \le \infty$ satisfy one of the three conditions
\begin{equation}
 \begin{cases}
n/ \epsilon <q\le p=\infty ,\\
 n/ \epsilon \le q\le p<\infty ,\\
q < n/ \epsilon  \
\text{and} \ q \le p < \frac{nq}{n-q\epsilon}.
\end{cases}\label{095304_17Dec26}
\end{equation}
Let $\varphi_0\in\mathcal{S}(\re^n)\backslash\{ 0\}$ and
set $\varphi (t,x)=e^{\frac{1}{2}it(\Delta -|x|^2)} \varphi_0(x)$.
If $v$ satisfies Assumption \ref{ass1-1},
then
 there exist $T>0$ and $C>0$ such that
    \begin{align*}
    \| u(t,\cdot) \|_{W^{p,q}_{\varphi (t,\cdot)}}
    \le C \|u_0\|_{M^{p,q}_{\varphi_0}},
    \quad u_0\in\mathcal{S}(\re^n)
    \end{align*}
 for all $t\in [-T,T]$, where $u(t,x)$ denotes the solution of
 \eqref{SE} in $C(\re ;L^2(\re^n))$
 with $u(0,x)=u_0(x)$.
\end{theorem}
To make historical comment, we consider the Schr\"odinger equation
$$
    i\partial_t u(t,x)=-\frac{1}{2}\Delta u(t,x)
 +V(t,x) u(t,x),  (t,x)\in
    \re\times\re^n
$$
until the end of this paragraph.
Cordero-Gr\"ochenig-Nicola-Rodino \cite{Cordero-Grochenig-Nicola-Rodino} and
Kato-Kobayashi-Ito \cite{K-K-I} have shown that
the solutions of Schr\"odinger equations with at most quadratic growth potential in modulation spaces $M^{p.p}$ is estmated by the same norm of the initial data. On the other hand, if the potential $V$ has sub-linear growth, Kato-Kobayashi-Ito \cite{K-K-I} has shown that the solutions  in modulation spaces $M^{p,q} $ is estimated
by the same norm of the initial functions for any $p,q $ with $1\le p,q \le \infty$.
In \cite{H-K-T}, Hamaoka, Takizawa and one of the authors has shown that the asssertions of Theorems \ref{main-estimate}--\ref{main-estimate-2} are valid if the potential $V$ has growth of order $2-\epsilon$ with $0<\epsilon <1$, while our theorems cover the case that the potentials are perturbed harmonic oscillators in this paper.

\begin{remark}
Hamaoka, Takizawa and one of the authors \cite{H-K-T} claimed
 that the assertion is true for the case that $q=\infty $ and $p=n/ \epsilon$ in the theorem 1.2, however the proof does not work for the case. So we exclude the case that $q=\infty$ and $p=n/\epsilon $ in Theorem \ref{main-estimate} and $p=\infty$ and $q=n/\epsilon$ in Theorem \ref{main-estimate-2} since we follow the proof of \cite{H-K-T} in this paper. But the assertions would be true. We will give the proof in the forthcoming paper.
\end{remark}

This paper is organized as follows.
In Section 2, we give some notations and recall the definitions and
 basic properties of wave packet transform and modulation spaces.
In Section 3, we give some properties concerning the orbit of the classical
 mechanics corresponding to the Schr\"odinger equation \eqref{SE}.
In Section 4, we prove Theorem \ref{main-estimate}--\ref{main-estimate-2}.

\section{Preliminaries}\label{Preliminaries}

\subsection{Notations}
For $x=(x_1, \ldots, x_n)\in\re^n$, we denote $\bra{x}=(1+|x|^2)^{\frac{1}{2}}$.
For a real valued function $V\in C^1(\re\times \re^n)$, we put
\begin{equation*}
   \nabla V(t,x_1,\ldots ,x_n)=(\partial_{x_1}V(t,x_1,\ldots ,x_n), \ldots, \partial_{x_n}V(t,x_1,\ldots ,x_n)).
\end{equation*}
Throughout this paper the letter $C$ denotes a constant, which may be different in each occasion.

\subsection{Wave Packet Transform}\label{Wave Packet Transform}
We recall the definition of the wave packet transform which is defined by C\'ordoba-Fefferman \cite{C-F-1}.
Wave packet transform is called short time Fourier transform or windowed Fourier transform in several literatures.
Let $f \in \mathcal{S}'(\re^n)$ and $\varphi \in \mathcal{S}(\re^n) \backslash \{0\}$.
Then the wave packet transform $W_\varphi f(x,\xi)$ of $f$ with the wave packet generated by a function $\varphi$ is defined by
\begin{equation*}
   W_\varphi f(x,\xi) = \int_{\re^n} \overline{\varphi(y-x)} f(y) e^{-iy\cdot\xi} dy.
\end{equation*}
We call such $\varphi$ window function.
Let $F$ be a function on $\re^n \times \re^n$.
Then the (informal) adjoint operator $W^{*}_\varphi$ of $W_\varphi$ is defined by
\begin{equation*}
   W^*_\varphi F(x) = \iint_{\re^{2n}} F(y,\xi) \varphi(x-y) e^{ix\cdot\xi} dy \dbar\xi
\end{equation*}
with $\dbar \xi = (2 \pi)^{-n} d \xi$.
It is known that for $\varphi, \psi \in \mathcal{S}(\re^n) \backslash \{0\}$ satisfying $(\psi,\varphi)_{L^2} \not= 0$, we have the inversion formula
\begin{equation*}
   \frac{1}{(\psi,\varphi)_{L^2}} W^*_\psi W_\varphi f = f, \quad f \in \mathcal{S}'(\re^n) \label{inversion formula}
\end{equation*}
([\ref{Grochenig}, Corollary 11.2.7]).

For the sake of convenience, we use the following notation
\begin{equation*}
   W_{\varphi(t,\cdot)} u(t,x,\xi) = \int_{\re^n} \overline{\varphi(t,y-x)} u(t,y) e^{-iy\cdot\xi} dy,
\end{equation*}
where $\varphi (t,x)$ and $u(t,x)$ are functions on  $\re\times\re^n$.

\subsection{Modulation Spaces and Wiener-amalgam Spaces}\label{MODULATION SPACES}
We recall the definition of modulation spaces $M^{p,q}$ and Wiener-amalgam spaces $W^{p,q}$.
Let $1 \leq p,q \leq \infty$ and $\varphi \in {\mathcal S}(\re^n) \backslash \{ 0 \}$.
Then the modulation space $M^{p,q}_\varphi(\re^n)=M^{p,q}$ (the Wiener-amalgam spaces $W^{p,q}_\varphi(\re^n)=W^{p,q}$) consists of all tempered distributions $f \in {\mathcal S}^\prime(\re^n)$ such that the norm
\begin{align*}
   \| f \|_{M^{p,q}_\varphi} &= \big\| \| W_\varphi f(x,\xi) \|_{L^p_x} \big\|_{L^q_\xi} = \| W_\varphi f(x,\xi) \|_{L^q_\xi L^p_x} \\
   \bigg( \text{resp.} \quad \| f \|_{W^{p,q}_\varphi} &= \big\| \| W_\varphi f(x,\xi) \|_{L^q_\xi} \big\|_{L^p_x} = \| W_\varphi f(x,\xi) \|_{L^p_x L^q_\xi} \bigg)
\end{align*}
is finite.

The spaces $M^{p,q}_\varphi(\re^n)$ and $W^{p,q}_\varphi(\re^n)$ are Banach spaces, whose definitions are independent of the choice of the window function $\varphi$, i.e., $M^{p,q}_\varphi (\re^n)= M^{p,q}_\psi(\re^n)$ and $W^{p,q}_\varphi (\re^n)= W^{p,q}_\psi(\re^n)$ for all $\varphi,\psi \in {\mathcal S}({\mathbb  R}^n) \backslash \{ 0 \}$ ([\ref{Feichtinger}, Theorem 6.1]).
This property is crucial in the sequel, since we choose a suitable window function $\varphi$ to estimate the modulation space norm.
If $1 \le p,q < \infty$ then $\mathcal{S}(\re^n)$ is dense in $M^{p,q}$ and $W^{p,q}$ ([\ref{Feichtinger}, Theorem 6.1]).
We also note $L^2 = M^{2,2} = W^{2,2}$, and $M^{p_1,q_1} \hookrightarrow M^{p_2,q_2}$ if $p_1 \le p_2, q_1 \le q_2$ ([\ref{Feichtinger}, Proposition 6.5]) and $W^{p,q} \hookrightarrow M^{p,q}$ ($M^{p,q} \hookrightarrow W^{p,q}$) if $p \le q$ (resp. $q \le p$).

\section{Estimate of the Jacobians}
The orbit of the classical mechanics corresponding to \eqref{SE} is described by the system of ordinary differential equations
\begin{equation}
\label{ODE}
   \left\{
      \begin{aligned}
         \dot{x}(s) &= \xi(s), \\
         \dot{\xi}(s) &= -x(s)-\nabla v(s,x(s)),
      \end{aligned}
   \right.
\end{equation}
where $x:\re\rightarrow \re^n$ and $\xi :\re\rightarrow \re^n$ (see also Fujiwara \cite{Fujiwara}). We denote $x(s;t,x,\xi ), \xi (s;t,x,\xi )$ by the pair of solutions to \eqref{ODE} with $x(t)=x, \xi (t)=\xi$.
\begin{lemma}
\label{lemma-1}
   Under the assumption \ref{ass1-1} on  $v(t,x)$, there exists $T>0$ such that
   \begin{equation*}
      \frac{1}{2}\le\left|\frac{\partial (x(s;t,x,\xi ))}{\partial(x)}\right| \le 2
   \end{equation*}
   uniformly with respect to $(x,\xi )$ in $\re^n\times \re^n$ for $|t|\le T$ and $s \in I_t$, where $\frac{\partial (x(s;t,x,\xi ))}{\partial(x)}$ is the Jacobian of $x(s;t,x,\xi )$ as a function $x\mapsto x(s;t,x,\xi )$, and $I_t = [\min\{0,t\},\max\{0,t\}]$.
\end{lemma}
\begin{proof}
   We write $x(s), \xi(s)$ as $x(s;t,x,\xi ), \xi (s;t,x,\xi)$ for abbreviation.
   Since $x(s), \xi(s)$ is the pair of the solutions to \eqref{ODE}, we have
   \begin{equation}
   \label{eq-ode-x}
      x(s)= x + (s-t) \xi - \int_{t}^{s}(s-\tau )(x(\tau)+\nabla v(\tau, x(\tau )))d\tau,
   \end{equation}
   from which we obtain
   \begin{equation}
   \label{eq-lemma-4}
      \frac{\partial x_j(s)}{\partial x_k}= \delta_{jk} - \int_{t}^{s} (s-\tau) \left( \frac{\partial x_j(\tau)}{\partial x_k} + \sum_{l=1}^{n} \partial_{x_l}\partial_{x_j} v(\tau, x(\tau)) \frac{\partial x_l(\tau )}{\partial x_k} \right) d\tau.
   \end{equation}
   Since $\partial_{x_l}\partial_{x_j} v(\tau, x(\tau )) $ is bounded with respect to $(\tau,t,x,\xi )$,
   we have
   \begin{align*}
   \label{eq-lemma-5}
      \left| \frac{\partial x_j(s)}{\partial x_k} \right| &\le \delta_{jk} + (1 + Cn) \left| \int_{t}^{s} |s-\tau| \sup_{|\tau|\le T, 1\le l\le n}\left|\frac{\partial x_l(\tau )}{\partial x_k}\right| d\tau\right| \\
      &\le 1 +(1 + Cn)T^2\sup_{|\tau |\le T, 1\le l\le n}\left|\frac{\partial x_l(\tau )}{\partial x_k}\right|,
   \end{align*}
   from which we get
   \begin{equation*}
   \label{eq-lemma-6}
      \sup_{|\tau|\le T, 1\le j,k\le n}\left|\frac{\partial x_j(\tau )}{\partial x_k}\right| \le 2,
   \end{equation*}
   for $|t|\le T$ with sufficiently small $T>0$. Taking $t \to 0$ for the both sides of \eqref{eq-lemma-4},
   \begin{equation*}
      \frac{\partial x_j(s;t,x,\xi)}{\partial x_k} \to \delta_{jk}
   \end{equation*}
   uniformly with respect to $(x,\xi)$ in $\re^n\times \re^n$. Hence we have
   \begin{equation*}
      \left| \frac{\partial (x(s;t,x,\xi))}{\partial(x)} \right| \to 1
   \end{equation*}
   as $t \to 0$ uniformly in $(x,\xi)$, which completes the proof.
\end{proof}
Let $\Phi_s: \re^n \ni x \mapsto x(s;t,x,\xi) \in \re^n$. By Lemma \ref{lemma-1}, we can apply Hadamard's inverse mapping theorem, and we can see that $\Phi_s$ is $C^1$ diffeomorphism. We write $X = x(s;t,x,\xi)$ and $x = \Phi_s^{-1} (t,X,\xi)$.
\begin{lemma}
\label{lemma-2}
   Under the assumption \ref{ass1-1} on  $V(t,x)$, there exists $T>0$ such that
   \begin{equation*}
      \frac{1}{2}\le\left|\frac{\partial (\xi (s;t,\Phi_s^{-1}(t,X,\xi),\xi ))}{\partial(\xi)}\right| \le 2
   \end{equation*}
   uniformly with respect to $(X,\xi )$ in $\re^n\times \re^n$ for $|t|\le T$ and $s \in I_t$.
\end{lemma}
\begin{proof}
   First, by a similar argument as in Lemma \ref{lemma-1}, we have
   \begin{equation}
   \label{eq-lemma-7}
      \left| \frac{\partial x_j(s;t,x,\xi)}{\partial \xi_k} \right| \leq C |t|
   \end{equation}
   for $|t| \le T$ with sufficiently small $T>0$ and $s \in I_t$. From \eqref{eq-ode-x}, we have
   \begin{multline*}
      X = \Phi_s^{-1}(t,X,\xi) + (s-t)\xi \\
      - \int_{t}^{s} (s-\tau) \big( x(\tau;t,\Phi_s^{-1}(t,X,\xi),\xi) + \nabla v(\tau,x(\tau;t,\Phi_s^{-1}(t,X,\xi),\xi)) \big) d\tau,
   \end{multline*}
   and differentiating both sides with respect to $\xi$, we obtain
   \begin{align*}
      0 &= \partial_{\xi_j} (\Phi_s^{-1})_k (t,X,\xi) + (s-t) \delta_{jk} \\
      &- \int_{t}^{s} (s-\tau)
      \begin{aligned}[t]
         &\bigg( \sum_{l=1}^{n} \partial_{\xi_j} (\Phi_s^{-1})_l (t,X,\xi) \times \partial_{x_l} x_k(\tau;t,\Phi_s^{-1}(t,X,\xi),\xi) \\
         &+ \partial_{\xi_j} x_k(\tau;t,\Phi_s^{-1}(t,X,\xi),\xi) \\
         &+ \begin{multlined}[t]
            \sum_{l,m=1}^{n} \partial_{x_l} \partial_{x_k} v(\tau,x(\tau;t,\Phi_s^{-1}(t,X,\xi),\xi)) \\
            \times \partial_{\xi_j} (\Phi_s^{-1})_m(t,X,\xi) \times \partial_{x_m} x_l(\tau;t,\Phi_s^{-1}(t,X,\xi),\xi)
         \end{multlined} \\
         &+ \sum_{l=1}^{n} \partial_{x_l} \partial_{x_k} v(\tau,x(\tau;t,\Phi_s^{-1}(t,X,\xi),\xi)) \times \partial_{\xi_j} x_l(\tau;t,\Phi_s^{-1}(t,X,\xi),\xi) \bigg) d\tau.
      \end{aligned}
   \end{align*}
   By Lemma \ref{lemma-1} and \eqref{eq-lemma-7}, we have
   \begin{equation*}
      \sup_{1 \le k \le n} |\partial_{\xi_j} (\Phi_s^{-1})_k(t,X,\xi)| \le C|t|,
   \end{equation*}
   that is, $\partial_{\xi_j} (\Phi_s^{-1})_k(t,X,\xi) \to 0$ as $t \to 0$ uniformly in $(X,\xi)$. By the same argument as in the above calculation, we obtain $\partial_{x_j} \xi_k(s;t,x,\xi) \to 0, \partial_{\xi_j} \xi_k(s;t,x,\xi) \to \delta_{jk}$ as $t \to 0$ uniformly in $(x,\xi)$. Hence we have
   \begin{align*}
      &\partial_{\xi_j} \left[ \xi_k(s;t,\Phi_s^{-1}(t,X,\xi),\xi) \right] \\
      &= \sum_{l=1}^{n} \partial_{x_l} \xi_k (s;t,\Phi_s^{-1}(t,X,\xi),\xi) \times \partial_{\xi_j} (\Phi_s^{-1})_l (t,X,\xi) + \partial_{\xi_j} \xi_k (s;t,\Phi_s^{-1}(t,X,\xi),\xi) \\
      &\to \delta_{jk},
   \end{align*}
   that is,
   \begin{equation*}
      \left| \frac{\partial (\xi(s;t,\Phi_s^{-1}(t,X,\xi),\xi))}{\partial(\xi)} \right| \to 1
   \end{equation*}
   as $t \to 0$ uniformly in $(X,\xi)$, which completes the proof.
\end{proof}

\section{Proofs of Theorems \ref{main-estimate}--\ref{main-estimate-2}}
For the proof, we use the transformed equation of \eqref{SE} by wave packet transform, which is obtained in \cite{K-K-I}. Transforming the initial value problem \eqref{SE} by the wave packet transform with $\varphi(t,x)=e^{\frac{1}{2}it(\Delta-|x|^2)}\varphi_0$ as a basic wave packet, we have
\begin{multline}
\label{trans-eq}
   W_{\varphi(t,\cdot)} u(t,x,\xi) = e^{-i\int_0^t h(s,x(s;t,x,\xi),\xi(s;t,x,\xi))ds} W_{\varphi_0} u_0(x(0;t,x,\xi),\xi(0;t,x,\xi)) \\
   -i \int_0^t e^{-i\int_\tau^t h(s,x(s;t,x,\xi),\xi(s;t,x,\xi))ds}Ru(\tau,x(\tau;t,x,\xi),\xi(\tau;t,x,\xi)) d\tau,
\end{multline}
where $h(t,x,\xi)=\frac{1}{2}|\xi|^2-\frac{1}{2}|x|^2 +v(t,x)-\nabla v(t,x)\cdot x$ and
\begin{multline*}
   Ru(t,x,\xi) = \frac{1}{\|\varphi(t,\cdot)\|^2_{L^2}} \sum_{j,k=1}^n \iiint_{\re^{3n}} \varphi_{jk}(t,y-x) v_{jk}(t,x,y) \varphi(t,y-z) \\
   \times W_{\varphi(t,\cdot)}u(t,z,\eta) e^{iy\cdot(\eta-\xi)} dz \dbar\eta dy,
\end{multline*}
where $\varphi_{jk}(t,y)=y_j y_k \overline{\varphi (t,y)}$ and $v_{jk}(t,x,y) = \int_0^1 \partial_{x_j}\partial_{x_k} v(t,x+\theta(y-x))(1-\theta)d\theta$. In this section, we only show in the case that $t>0$.
\begin{proof}[\bf{Proof of Theorem \ref{main-estimate}}]
   Taking $L^p$ norm with respect to $x$ and $L^q$ norm with respect to $\xi$ of the both sides of \eqref{trans-eq}, we have
   \begin{multline}
   \label{eq-transformed-est-1}
      \| u(t,\cdot) \|_{M^{p,q}_{\varphi(t,\cdot)}} \le \| W_{\varphi_0} u_0(x(0;t,x,\xi),\xi(0;t,x,\xi)) \|_{L^q_\xi L^p_x} \\
      + \int_0^t \| Ru(\tau ,x(\tau;t,x,\xi), \xi(\tau;t,x,\xi)) \|_{L^q_\xi L^p_x} d\tau.
   \end{multline}
   Next we estimate the first term of the right hand side of \eqref{eq-transformed-est-1}.
   Changing variable $x$ to $X = x(0;t,x,\xi )$, we have with Lemma \ref{lemma-1}
   and Minkowski's inequality
   \begin{align*}
      &\| W_{\varphi_0} u_0(x(0;t,x,\xi),\xi(0;t,x,\xi))\|_{L^q_\xi L^p_x} \\
      &= \big\| \| W_{\varphi_0} u_0(x(0;t,x,\xi),\xi(0;t,x,\xi))\|_{L^p_x} \big\|_{L^q_\xi} \\
      &= \Bigg\| \left\| W_{\varphi_0} u_0(X,\xi(0;t,\Phi_0^{-1}(t,X,\xi),\xi))\frac{\partial (x)}{\partial (X)} \right\|_{L^p_X} \Bigg\|_{L^q_\xi} \\
      &\le C \big\| \| W_{\varphi_0} u_0(X,\xi(0;t,\Phi_0^{-1}(t,X,\xi),\xi)) \|_{L^p_X} \big\|_{L^q_\xi} \\
      &= C \left\| \int\left| W_{\varphi_0} u_0(X,\xi(0;t,\Phi_0^{-1}(t,X,\xi),\xi))\right|^p dX \right\|^{1/p}_{L^{q/p}_\xi}\\
      &\le C \left( \int \left\| |W_{\varphi_0} u_0(X,\xi(0;t,\Phi_0^{-1}(t,X,\xi),\xi))|^p\right\|_{L^{q/p}_\xi}dX \right)^{1/p} \\
      &= C \big\| \| W_{\varphi_0} u_0(X,\xi(0;t,\Phi_0^{-1}(t,X,\xi),\xi)) \|_{L^q_\xi} \big\|_{L^p_X}.
   \end{align*}
   Changing variable $\xi$ to $\Xi = \xi(0;t,\Phi_0^{-1}(t,X,\xi),\xi)$ with Lemma \ref{lemma-2}, we have
   \begin{align}
      &\| W_{\varphi_0} u_0(x(0;t,x,\xi),\xi(0;t,x,\xi))\|_{L^q_\xi L^p_x} \nonumber \\
      &\le C \Bigg\| \left\| W_{\varphi_0} u_0(X,\Xi) \frac{\partial (\xi)}{\partial (\Xi)} \right\|_{L^q_\Xi} \Bigg\|_{L^p_X} \nonumber \\
      &\le C \big\| \| W_{\varphi_0} u_0(X,\Xi) \|_{L^q_\Xi} \big\|_{L^p_X} \nonumber \\
      &= C \| u_0 \|_{W^{p,q}_{\varphi_0}}. \label{eq-main-term-est-1}
   \end{align}
   Thirdly we estimate the second term of the right hand side of \eqref{eq-transformed-est-1}.
   The same argument as in the second part of this proof yields
   \begin{align*}
      &\| Ru(\tau ,x(\tau;t,x,\xi), \xi(\tau;t,x,\xi))\|_{L^q_\xi L^p_x} \\
      &\le C \| Ru(\tau ,X, \xi(\tau;t,\Phi_\tau^{-1}(t,X,\xi),\xi))\|_{L^p_X L^q_\xi} \\
      &\le C \| Ru(\tau ,X, \Xi )\|_{L^p_X L^q_\Xi}.
   \end{align*}
   The fact that $(1-\Delta_y)e^{iy\cdot(\eta-\xi)}= \bra{\eta-\xi}^2 e^{iy\cdot(\eta-\xi)}$ and integration by parts yield that
   \begin{align}
      & \big\| \| Ru(\tau,x,\xi) \|_ {L^q_\xi} \big\|_{L^p_x} \nonumber \\
      &\le
      \begin{multlined}[t]
         \frac{1}{\| \varphi(\tau,\cdot) \|_{L^2}^2} \sum_{j,k=1}^{n} \Bigg\| \bigg\| \iiint_{\re^{3n}} |(1-\Delta_y)^N [\varphi_{jk}(\tau,y-x) v_{jk}(\tau,x,y) \nonumber  \varphi(\tau,y-z) ]| \\
         \times \frac{|W_{\varphi(\tau,\cdot)}u(\tau,z,\eta)|}{\bra{\eta-\xi}^{2N}} dz \dbar\eta dy \bigg\|_{L_\xi^q} \Bigg\|_{L^p_x}
      \end{multlined} \nonumber \\
      &
      \begin{multlined}[b]
         \le C \frac{1}{\| \varphi(\tau,\cdot) \|_{L^2}^2} \sum_{j,k=1}^n \sum_{|\beta_1|+|\beta_2|+|\beta_3| \le 2N} \Bigg\| \bigg\|  \iiint_{\re^{3n}} |\partial_y^{{\beta}_1} \varphi_{jk}(\tau,y-x) \partial_y^{\beta_2} v_{jk}(\tau,x,y) \\
         \times \partial_y^{\beta_3} \varphi(\tau,y-z)| \frac{|W_{\varphi(\tau,\cdot)}u(\tau,z,\eta)|}{\bra{\eta-\xi}^{2N}} dz \dbar\eta dy \bigg\|_{L^q_\xi} \Bigg\|_{L^p_x}.
      \end{multlined} \label{eq-remainder-term-est-1}
   \end{align}
   Since $(1+|A|)^\epsilon \le (1+|A+B|)^\epsilon (1+|B|)^\epsilon$, we have $(1+|A+B|)^{-\epsilon} \le (1+|A|)^{-\epsilon} (1+|B|)^\epsilon$, from which we have
   \begin{align*}
      |\partial_y^{\beta_2} v_{jk}(\tau,x,y)| &= \left| \int_0^1 \partial_x^{\beta_2} \partial_{x_j} \partial_{x_k} v(\tau,x+\theta(y-x)) \theta^{|\beta_2|} (1-\theta) d\theta \right| \\
      &\le \int_0^1 C(1+|x+\theta(y-x)|)^{-\epsilon} d\theta \\
      &\le C (1+|x|)^{-\epsilon} (1+|y-x|)^\epsilon.
   \end{align*}
   The above inequality and \eqref{eq-remainder-term-est-1} show that
   \begin{align}
      &\big\| \| Ru(\tau,x,\xi ) \|_ {L^q_\xi} \big\|_{L^p_x} \nonumber \\
      &
      \begin{multlined}[b]
         \le C \frac{1}{\| \varphi(\tau,\cdot) \|_{L^2}^2} \sum_{j,k=1}^n \sum_{|\beta_1|+|\beta_3| \le 2N} \Bigg\| \bigg\| \iiint_{\re^{3n}} \bra{y-x}^\epsilon|\partial_y^{{\beta}_1} \varphi_{jk}(\tau,y-x)| \\
         \times | \partial_y^{\beta_3} \varphi(\tau,y-z)| \frac{|W_{\varphi(\tau,\cdot)}u(\tau,z,\eta)|}{\bra{\eta-\xi}^{2N}} \bra{x}^{{-\epsilon}} dz \dbar\eta dy \bigg\|_{L^q_\xi} \Bigg\|_{L^p_x}.
      \end{multlined} \label{eq-remainder-term-est-2}
   \end{align}
   H\"older's inequality, Hausdorff-Young's inequality and Minkowski's inequality
   show with $r>1, 1/p=1/r+1/r', \epsilon r>n, r' \geq q$
   that
   \begin{align*}
      &\big\| \| Ru(\tau,x,\xi) \|_{L^q_\xi} \big\|_{L^p_x} \\
      &\le
      \begin{multlined}[t]
         C \frac{1}{\| \varphi(\tau,\cdot) \|_{L^2}^2} \sum_{j,k=1}^{n} \sum_{|\beta_1|+|\beta_3| \le 2N} \| \bra{\cdot}^{-\epsilon} \|_{L^r} \| \bra{\cdot}^{-2N} \|_{L^1} \\
         \times \| \bra{\cdot}^\epsilon \partial^{\beta_1} \varphi_{jk}(\tau,\cdot) \|_{L^1} \| \partial^{\beta_3} \varphi(\tau,\cdot) \|_{L^1} \big\| \| W_{\varphi(\tau,\cdot)} u(\tau,x,\xi) \|_{L^q_\xi} \big\|_{L^{r'}_x}
      \end{multlined} \\
      &\le
      \begin{multlined}[t]
         C \frac{1}{\| \varphi(\tau,\cdot) \|_{L^2}^2} \sum_{j,k=1}^{n} \sum_{|\beta_1|+|\beta_3| \le 2N} \| \bra{\cdot}^{-\epsilon} \|_{L^r} \| \bra{\cdot}^{-2N} \|_{L^1} \\
         \times \| \bra{\cdot}^\epsilon \partial^{\beta_1} \varphi_{jk}(\tau,\cdot) \|_{L^1} \| \partial^{\beta_3} \varphi(\tau,\cdot) \|_{L^1} \big\| \| W_{\varphi(\tau,\cdot)} u(\tau,x,\xi) \|_{L^{r'}_x} \big\|_{L^q_\xi}
      \end{multlined} \\
      &\le C \| u(\tau,\cdot) \|_{M^{r',q}_{\varphi(\tau,\cdot)}},
   \end{align*}
   which and the fact that $M^{p_1,q} \hookrightarrow M^{p_2,q}$ with $p_1 \le p_2$ shows that
   \begin{equation*}
      \big\| \| Ru(\tau,x,\xi) \|_{L^q_\xi} \big\|_{L^p_x} \le C \| u(\tau,\cdot) \|_{M^{p,q}_{\varphi(\tau,\cdot)}},
   \end{equation*}
   thus we have
   \begin{equation}
   \label{eq-remainder-term-est-3}
      \| Ru(\tau ,x(\tau;t,x,\xi), \xi(\tau;t,x,\xi)) \|_{L^q_\xi L^p_x} \le C \| u(\tau,\cdot) \|_{M^{p,q}_{\varphi(\tau,\cdot)}}.
   \end{equation}
   From \eqref{eq-transformed-est-1}, \eqref{eq-main-term-est-1} and \eqref{eq-remainder-term-est-3}, we have
   \begin{equation*}
      \| u(t,\cdot) \|_{M^{p,q}_{\varphi(t,\cdot)}} \le C_1 \| u_0 \|_{W^{p,q}_{\varphi_0}} + C_2 \int_0^t \| u(\tau,\cdot) \|_{M^{p,q}_{\varphi(\tau,\cdot)}} d\tau,
   \end{equation*}
   which and Gronwall's inequality completes the proof.
\end{proof}

\begin{proof}[\bf{Proof of Theorem \ref{main-estimate-2}}]
   We have by the same argument as in the proof of Theorem \ref{main-estimate}
   \begin{align}
   \label{eq-transformed-est-2}
      \| u(t,\cdot) \|_{W^{p,q}_{\varphi(t,\cdot)}} &\le
      \begin{multlined}[t]
         \| W_{\varphi_0} u_0(x(0;t,x,\xi),\xi(0;t,x,\xi)) \|_{L^p_x L^q_\xi} \\
         + \int_0^t \| Ru(\tau, x(\tau;t,x,\xi), \xi(\tau;t,x,\xi)) \|_{L^p_x L^q_\xi} d\tau
      \end{multlined} \nonumber \\
      &\le
      C_1 \| u_0 \|_{M^{p,q}_{\varphi_0}} + C \int_0^t \big\| \| Ru(\tau,x,\xi) \|_{L^p_x} \big\|_{L^q_\xi} d\tau.
   \end{align}
   For the second term of the right hand side of \eqref{eq-transformed-est-2}, the same argument as \eqref{eq-remainder-term-est-2} and the fact that $\bra{x}^{-\epsilon} \le C \bra{y-x}^\epsilon \bra{y-z}^\epsilon \bra{z}^{-\epsilon}$ yield that
   \begin{align*}
      &\big\| \| Ru(\tau,x,\xi) \|_{L^p_x} \big\|_{L^q_\xi} \\
      &\le \begin{multlined}[t]
         C \frac{1}{\| \varphi(\tau,\cdot) \|_{L^2}^2} \sum_{j,k=1}^n \sum_{|\beta_1|+|\beta_3| \le 2N} \Bigg\| \bigg\| \iiint_{\re^{3n}} \bra{y-x}^{2\epsilon} |\partial_y^{{\beta}_1} \varphi_{jk}(\tau,y-x)| \nonumber \\
         \times \bra{y-z}^\epsilon | \partial_y^{\beta_3} \varphi(\tau,y-z)| \frac{\bra{z}^{-\epsilon} |W_{\varphi(\tau,\cdot)}u(\tau,z,\eta)|}{\bra{\eta-\xi}^{2N}} dz \dbar\eta dy  \bigg\|_{L^p_x} \Bigg\|_{L^q_\xi}.
      \end{multlined}
   \end{align*}
   By the same argument as in the proof of Theorem \ref{main-estimate} with $1 + 1/p = 1/p' + 1/p'', 1/p' = 1/r + 1/p, \epsilon r > n, p' \le q$, we have
   \begin{align}
      &\big\| \| Ru(\tau,x,\xi) \|_{L^p_x} \big\|_{L^q_\xi} \nonumber \\
      &\le
      \begin{multlined}[t]
         C \frac{1}{\| \varphi(\tau,\cdot) \|_{L^2}^2} \sum_{j,k=1}^{n} \sum_{|\beta_1|+|\beta_3| \le 2N} \| \bra{\cdot}^{2\epsilon} \partial^{\beta_1} \varphi_{jk}(\tau,\cdot) \|_{L^1} \| \bra{\cdot}^\epsilon \partial^{\beta_3} \varphi(\tau,\cdot) \|_{L^{p''}} \\
         \times \| \bra{\cdot}^{-2N} \|_{L^1} \big\| \| \bra{x}^{-\epsilon} W_{\varphi(\tau,\cdot)} u(\tau,x,\xi) \|_{L^{p'}_x} \big\|_{L^q_\xi}
      \end{multlined} \nonumber \\
      &\le
      \begin{multlined}[t]
         C \frac{1}{\| \varphi(\tau,\cdot) \|_{L^2}^2} \sum_{j,k=1}^{n} \sum_{|\beta_1|+|\beta_3| \le 2N} \| \bra{\cdot}^{2\epsilon} \partial^{\beta_1} \varphi_{jk}(\tau,\cdot) \|_{L^1} \| \bra{\cdot}^\epsilon \partial^{\beta_3} \varphi(\tau,\cdot) \|_{L^{p''}} \\
         \times \| \bra{\cdot}^{-2N} \|_{L^1} \big\| \bra{x}^{-\epsilon} \| W_{\varphi(\tau,\cdot)} u(\tau,x,\xi) \|_{L^q_\xi} \big\|_{L^{p'}_x}
      \end{multlined} \nonumber \\
      &\le
      \begin{multlined}[t]
         C \frac{1}{\| \varphi(\tau,\cdot) \|_{L^2}^2} \sum_{j,k=1}^{n} \sum_{|\beta_1|+|\beta_3| \le 2N} \| \bra{\cdot}^{2\epsilon} \partial^{\beta_1} \varphi_{jk}(\tau,\cdot) \|_{L^1} \| \bra{\cdot}^\epsilon \partial^{\beta_3} \varphi(\tau,\cdot) \|_{L^{p''}} \\
         \times \| \bra{\cdot}^{-2N} \|_{L^1} \| \bra{\cdot}^{-\epsilon} \|_{L^r} \big\| \| W_{\varphi(\tau,\cdot)} u(\tau,x,\xi) \|_{L^q_\xi} \big\|_{L^p_x}
      \end{multlined} \nonumber \\
      &\le C \| u(\tau,\cdot) \|_{W^{p,q}_{\varphi(\tau,\cdot)}}, \label{eq-remainder-term-est-4}
   \end{align}
   which together with \eqref{eq-transformed-est-2} and Gronwall's inequality completes the proof.
\end{proof}


\address{
Yoshiaki Odashima\\
Department of Mathematics,\\
1-15-1 Faculty of Science, \\
Tokyo University of Science,\\
Kagurazaka 1-3, Shinjuku-ku, \\
Tokyo 162-8601, Japan}
{1125508@ed.tus.ac.jp}

\address{
Shingo Ito\\
College of Liberal Arts and Sciences,\\
 Kitasato University,\\
 Kitasato 1-15-1, Minami-ku,\\
 Sagamihara,\\
 Kanagawa 252-0373, Japan}
{singoito@kitasato-u.ac.jp}

\address{
Keiichi Kato\\
Department of Mathematics,\\
 Faculty of Science, \\
Tokyo University of Science,\\
Kagurazaka 1-3, Shinjuku-ku, \\
Tokyo 162-8601, Japan}
{kato@rs.tus.ac.jp}

\end{document}